\documentclass[11pt]{amsart}
\usepackage[margin=1.12in]{geometry}
\usepackage{amsmath,amssymb,amsthm,mathtools,booktabs,array,microtype,longtable,mathrsfs}
\usepackage[hidelinks]{hyperref}

\newtheorem{theorem}{Theorem}[section]
\newtheorem{lemma}[theorem]{Lemma}
\newtheorem{proposition}[theorem]{Proposition}

\theoremstyle{remark}

\numberwithin{equation}{section}

\title[Complete minimal hypersurfaces in $H^4(-1)$]{Complete minimal hypersurfaces with \\ constant scalar curvature in $H^4(-1)$}
\author [Q.-M. Cheng, F. Li  and G. Wei]{Qing-Ming Cheng, Fengjiang Li{$^+$}  and Guoxin Wei{$^+$}}
\address{Qing-Ming Cheng \newline
\indent
Mathematical Science Research Center, \newline 
\indent Chongqing University of Technology, Chongqing 400054, P. R. China. 
\vskip 1mm
\indent
Osaka Central Advanced Mathematical Institute \newline
\indent
Osaka Metropolitan University, Osaka 558-8585, Japan. \newline
\indent qingmingcheng@yahoo.com, chengqingming@cqut.edu.cn }
\address{Fengjiang Li \newline
\indent
Mathematical Science Research Center, \newline 
\indent Chongqing University of Technology, Chongqing 400054, P. R. China. \newline 
\indent fengjiangli@cqut.edu.cn }

\address{Guoxin Wei \newline
\indent   School of Mathematical Sciences, \newline 
\indent  South China Normal University, Guangzhou 510631, P. R. China. \newline 
\indent weiguoxin@tsinghua.org.cn}

\thanks{$+$ Fengjiang Li  and Guoxin Wei are the corresponding authors.}
\thanks{*This work was supported by the National Natural Science Foundation of China (Grant Nos.
12301062, 12571050, 12671065), the Natural Science Foundation of Chongqing
(No. CSTB2024NSCQ-MSX0537), and the Japan Society for the Promotion of Science Grant-in-Aid
for Scientific Research (C) (Grant No. 25K06992).}
\date{}


\begin{document}
\begin{abstract}
Let $X:M^3\to H^4(-1)$ be a 3-dimensional complete minimal hypersurface with
constant scalar curvature in $H^4(-1)$. In this paper, we prove that $X(M^3)$
is the hyperbolic space $H^3(-1)$, which 
gives a complete classification of complete minimal hypersurfaces with
constant scalar curvature in $H^4(-1)$.
\end{abstract}

\maketitle

\section{Introduction}
Let $X:M^3\to H^4(-1)$ be a 3-dimensional connected minimal hypersurface.
We denote the shape operator and the second fundamental form by
$\mathbf A$ and $\vec h$, respectively.
Put $S=|\vec h|^2$ and $f_k=\operatorname{tr}(\mathbf A^k)$.
The Gauss equation implies that the scalar curvature is constant if and only if $S$ is constant.
In this paper, hypersurfaces are connected and immersed unless otherwise stated.

For minimal hypersurfaces in the unit sphere, Simons~\cite{Simons}
proved the first pinching theorem. Namely, for an $n$-dimensional compact minimal hypersurface,
if $S\leq n$, then $S=0$ or $S=n$.
Chern, do Carmo and Kobayashi~\cite{CDK} and Lawson~\cite{Lawson}
classified the equality case.
For the second pinching problem, Peng--Terng~\cite{PT1,PT2} 
Yang--Cheng~\cite{YC91, YC94,YC98} obtained further
gap estimates toward the Chern conjecture.
Recently, Cheng--Li--Wei--Yin~\cite{CLWY} proved that $S>3n/2$
if $S>n$ for complete minimal hypersurfaces of dimension $n\ge4$
with constant scalar curvature in the unit sphere.
Their result does not require $f_3$ to be constant.

In Euclidean space, Cheng--Wan~\cite{CW} proved that a complete
minimal hypersurface with constant scalar curvature in $\mathbb R^4$
is a hyperplane.

Few results are known about complete minimal hypersurfaces with constant scalar curvature in hyperbolic space $H^{n+1}(-1)$.
One proposes the following conjecture.

\vskip2mm
\noindent
{\bf Conjecture}.
A complete minimal hypersurface with constant scalar curvature in
the hyperbolic space $H^{n+1}(-1)$ is isometric to the hyperbolic
space $H^n(-1)$.
\vskip2mm

Recently, Cheng--Peng~\cite{CP} have proven that, for $n=3$,
$S\le21/29$ holds.

Our main purpose in this paper is to resolve the above conjecture for $n=3$.
We obtain the following.

\begin{theorem}\label{thm:main}
Let $X:M^3\to H^4(-1)$ be a 3-dimensional complete minimal hypersurface with
constant scalar curvature. Then $X(M^3)$ is the
hyperbolic space $H^3(-1)$.
\end{theorem}

We use the notation and basic formulas of Cheng--Peng~\cite{CP}.
By making use of the generalized maximum principle of
Omori~\cite{Omori} and  Yau~\cite{Yau}, 
we obtain our estimates. In order to do it, we need to compute all components of the second covariant 
derivatives and third covariant 
derivatives of the second fundamental form, which is a substantial problem.
We divide the possible first covariant derivatives into three cases.
The covariant identities are differentiated before their limiting
values are substituted.

In Section~\ref{sec:prelim}, we give the notation and lemmas.
In Section~3, we rule out the occurrence of exactly two distinct principal curvatures at a point.
In Section~4, we prove Theorem~\ref{thm:main}.

\section{Notation and lemmas}\label{sec:prelim}
Throughout the paper, hypersurfaces are smooth, connected and immersed.
When necessary, we pass to a connected normal orientation cover.
This cover is complete with its induced metric.
We write $\mathbf A$ for the shape operator and choose a principal frame
at the point under consideration, so that $h_{ij}=\lambda_i\delta_{ij}$.
Unless stated otherwise, every index ranges from $1$ to $3$.

We use $h_{ij}$ for the second fundamental form,
$h_{ijk}=\nabla_kh_{ij}$, $h_{ijkl}=\nabla_l\nabla_kh_{ij}$ and $h_{ijklm}=\nabla_m\nabla_l\nabla_kh_{ij}$.
Set
\[
 H=\tfrac13\sum_i h_{ii},\quad S=\sum_{i, j}h_{ij}^2,\quad
 f_3=\sum_{i, j, k}h_{ij}h_{jk}h_{ki},\quad
 f_4=\sum_{i, j, k,l}h_{ij}h_{jk}h_{kl}h_{li}.
\]
In a principal frame, define
\[
 A=\sum_{i, j, k}\lambda_i^2h_{ijk}^2,\quad
 B=\sum_{i, j, k}\lambda_i\lambda_jh_{ijk}^2,\quad
 C=\sum_{i, j, k}\lambda_i h_{ijk}^2.
\]
In this paper, we assume $H=0$. The Gauss equations and Codazzi equations are given
\begin{equation}\label{eq:2.1}
\begin{aligned}
&R_{ijkl}=-(\delta_{ik}\delta_{jl}-\delta_{il}\delta_{jk})+(h_{ik}h_{jl}-h_{il}h_{jk}), \\
&  R_{ij}=-2\delta_{ij}-\sum_kh_{ik}h_{kj}, \quad R=-6-S,\\
&h_{ijk}=h_{ikj}.
\end{aligned}
\end{equation}
The Ricci identities are given
\begin{equation}\label{eq:2.2}
h_{ijkl}-h_{ijlk}=\sum_mh_{im}R_{mjkl}+\sum_mh_{mj}R_{mikl}
\end{equation}
Further,  Simons and higher-derivative identities in the conventions
of Cheng--Peng~\cite[Section 2]{CP}; see also~\cite{Simons, PT1}, are given.
For $H=0$ and constant $S$, they read
\begin{equation}\label{eq:basic}
\begin{aligned}
& \Delta h_{ij}=-(S+3)h_{ij}, \quad 
 \sum_{i,j,k} h_{ijk}^2=S(S+3),\\
 &\sum_{i,j,k,l} h_{ijkl}^2=S(S+3)(S+9)+3(A-2B),\\
 &\tfrac13\Delta f_3=-(S+3)f_3+2C, \quad 
 \tfrac14\Delta f_4=-(S+3)f_4+2A+B.
\end{aligned}
\end{equation}
These conventions agree with~\cite{CP}. For the present three-dimensional hypersurface, $f_4=S^2/2$.
\\
Define $\bar P_{ijklm}=h_{ijklm}-h_{ijlkm}$ and
$\bar Q_{ijklm}=h_{ijklm}-h_{ijkml}$. The Ricci identities give
\begin{equation}\label{eq:PQ}
\begin{aligned}
 \bar P_{ijklm}=\sum_r(&h_{irm}R_{rjkl}+h_{rjm}R_{rikl}
                     +h_{ir}R_{rjkl;m}+h_{rj}R_{rikl;m}),\\
 \bar Q_{ijklm}=\sum_r(&h_{rjk}R_{rilm}+h_{irk}R_{rjlm}
                               +h_{ijr}R_{rklm}).
\end{aligned}
\end{equation}
Putting  $\bar {\mathcal P}_{ijklm;n}=h_{ijklmn}-h_{ijlk mn}$,
$\bar {\mathcal  Q}_{ijklm;n}=h_{ijklmn}-h_{ijkmln}$, and
$\mathcal U_{ijklmn}=h_{ijklmn}-h_{ijklnm}$. 
From \eqref{eq:PQ}, we have 
\begin{align*}
 \bar {\mathcal  P}_{ijklm;n}=\sum_r\big(&h_{irmn}R_{rjkl}
   +h_{irm}R_{rjkl;n}+h_{irn}R_{rjkl;m}+h_{ir}R_{rjkl;mn}\\
 &+h_{rjmn}R_{rikl}
   +h_{rjm}R_{rikl;n}+h_{rjn}R_{rikl;m}+h_{rj}R_{rikl;mn}\big),\\
\bar{ \mathcal  Q}_{ijklm;n}=\sum_r\big(&h_{rjkn}R_{rilm}+h_{rjk}R_{rilm;n}
   +h_{irkn}R_{rjlm}+h_{irk}R_{rjlm;n}\\
 &+h_{ijrn}R_{rklm}+h_{ijr}R_{rklm;n}\big),\\
 \mathcal U_{ijklmn}=\sum_r\big(&h_{rjkl}R_{rimn}+h_{irkl}R_{rjmn}
                    +h_{ijrl}R_{rkmn}+h_{ijkr}R_{rlmn}\big).
\end{align*}
The curvature derivatives are obtained
from \eqref{eq:2.1}; explicitly,
\begin{align*}
 R_{ijkl;m}={}&h_{ikm}h_{jl}+h_{ik}h_{jlm}
                            -h_{ilm}h_{jk}-h_{il}h_{jkm},\\
 R_{ijkl;mn}={}&h_{ikmn}h_{jl}+h_{ikm}h_{jln}
                 +h_{ikn}h_{jlm}+h_{ik}h_{jlmn}\\
              &-h_{ilmn}h_{jk}-h_{ilm}h_{jkn}
                 -h_{iln}h_{jkm}-h_{il}h_{jkmn}.
\end{align*}

\begin{lemma}[Omori~\cite{Omori}]\label{lem:omori}
Let $M$ be a complete Riemannian manifold with sectional curvature bounded from below.
If $u\in C^2(M)$ is bounded above, there is a sequence $p_m\in M$ such that
\[
 u(p_m)\longrightarrow\sup_Mu,\qquad
 |\nabla u|(p_m)\longrightarrow0,\qquad
 \nabla^2u(p_m)\le\frac1m g(p_m).
\]
For a bounded-below function, apply this assertion to $-u$.
\end{lemma}
If $S$ is  constant, the Gauss equation gives a uniform lower bound for
sectional curvature. Moreover, for every fixed $r$,  $f_r$ is bounded.
If $S$ is constant, the covariant derivatives of the second fundamental form
of each fixed order are uniformly bounded (see Lemma~\ref{lem:bounds}).

\begin{lemma}[Cartan~\cite{Cartan}]\label{lem:cartan}
A minimal hypersurface in $H^{n+1}(-1)$ with locally constant principal
curvatures is totally geodesic.
\end{lemma}

\begin{proposition}[Cheng--Peng~\cite{CP}]\label{prop:CPbound}
A complete minimal hypersurface in $H^4(-1)$ with constant scalar
curvature satisfies $0\le S\le21/29$.
\end{proposition}

\section{Minimal hypersurfaces with two distinct principal curvatures}

In this section, we will prove the following theorem:
\begin{theorem}\label{thm:3.1} There are  no  minimal hypersurfaces  $X:M^3\to H^4(-1)$ with
constant scalar curvature such that the distinct principal curvatures are two at some point. 
\end{theorem}
Since $X:M^3\to H^4(-1)$ is minimal and $S$ is constant, we have
$$
\sum_ih_{iik}=0, \quad \sum_i\lambda_ih_{iik}=0.
$$
If the distinct principal curvatures are two at point $p_0$, we can assume $\lambda_1=\lambda_2=\lambda$ and $\lambda_3=-2\lambda$ 
by a permutation of principal curvatures. In this case,
by a rotation of $e_1$ and  $e_2$,  we can assume $h_{123}=0$ at $p_0$. Thus, we have 
\begin{equation}\label{eq:3.1}
h_{33k}=0, \quad h_{11k}=-h_{22k},  \quad h_{123}=0.
\end{equation}
Indeed, for each $k$, subtracting $\lambda\sum_i h_{iik}=0$ from
$\sum_i\lambda_i h_{iik}=0$ gives $-3\lambda h_{33k}=0$.
Here $\lambda\ne0$, since the two principal curvatures are distinct.
The symmetric matrix $(h_{ij3})_{1\le i,j\le2}$ can be diagonalized
by an orthogonal change in the first two frame vectors.
Letting
\begin{equation*}
a=h_{113}^{2}, \ \ b=h_{111}^{2}+h_{112}^{2},
\end{equation*}
we infer 
\begin{equation}\label{eq:3.2}
6a+4b=S(S+3)=6\lambda^2(6\lambda^2+3).
\end{equation}
In fact, the symmetry of $h_{ijk}$ gives
\[
 \sum_{ijk}h_{ijk}^2=h_{111}^2+h_{222}^2
 +3(h_{112}^2+h_{122}^2+h_{113}^2+h_{223}^2)=4b+6a.
\]
Hereafter in this section, our computations are at $p_0$. 
The following lemmas were proved by Cheng and Peng~\cite{CP}.
\begin{lemma} \label{lem:3.2} At $p_0$, 
$h_{ijkl}$ are symmetric in $i, j, k, l$ except on the multisets  $\{1,1,3,3\}, \{2,2,3,3\}$  and
\begin{equation*}
\begin{split}
&h_{3311}=h_{3322}=\frac{2}{3\lambda}{(a+b)}, \
h_{3333}=\frac{2a}{3\lambda}, \
h_{3312}=0,  \\
 &h_{3323}=\frac{2}{3\lambda}h_{112}h_{113},\
h_{1111}=h_{2222}, \
h_{1133}=h_{2233}=-\frac{a}{3\lambda}\\
&h_{3313}=\frac{2}{3\lambda}h_{111}h_{113}, \ h_{1112}=-h_{2221}.
\end{split}
\end{equation*}
\end{lemma}
\begin{lemma}\label{lem:3.3} At $p_0$, 
\begin{equation}\label{3.1}
x+2y=\frac{26}{9}a^{2}+\frac{7}{18}ab-b^{2}+\frac{5}{4}Sb,
\end{equation}
where
\begin{equation*}
\begin{split}
x=\lambda^{2}[3(h_{1123}^{2}+h_{2213}^{2})+h_{1113}^{2}+h_{2223}^{2}], \ \
y=\lambda^{2}(h_{1111}^{2}+h_{1112}^{2})+(a+b)\lambda h_{1111}.
\end{split}
\end{equation*}
\end{lemma}
\begin{lemma}\label{lem:3.4} At $p_0$, 
\begin{equation}
\label{3.2}
x+4a\lambda h_{1111}=-\frac{34}{9}a^{2}-\frac{4}{3}ab+\frac{4}{3}b^{2}
+\lambda^{2}(72\lambda^{2}+18)a+\lambda^{2}(40\lambda^{2}+8)b.
\end{equation}
\end{lemma}
\begin{proposition}\label{lem:3.5}
$a \neq 0$ at $p_0$ holds.
\end{proposition}
\begin {proof}
Suppose $a=0$.  We have  $4b=S(S+3)>0$ from \eqref{eq:3.2}. According to
Lemma \ref{lem:3.3} and Lemma \ref{lem:3.4}, we have 
\[
 0\le-\frac{35}{18}b^2-\frac{13}{12}S^2b<0,
\]
which was proven in  Cheng--Peng~\cite[Section 3]{CP}.
This is a contradiction.
\end{proof}

\begin{proposition}\label{lem:3.6}
$b \neq 0$ at $p_0$ holds.
\end{proposition}
\begin{proof}
Suppose $b=0$. Then $h_{111}=h_{112}=0$, $6a=S(S+3)>0$ and $S=6\lambda^2$.
Since $\sum_ih_{ii}=0$ and $S$ is constant, we have
\[
 \sum_ih_{iikl}=0,\qquad
 3\lambda h_{33kl}=\sum_{i,j}h_{ijk}h_{ijl}.
\]
From 
$$
\sum_{i,j,k}h_{ijk}h_{ijkl}=0, \quad \sum_ih_{iikl}=0,
$$
we have 
\begin{equation}\label{eq:3.7}
h_{1113}=h_{2213}=h_{3313}=h_{1123}=h_{2223}=h_{3323}=h_{3312}=0.
\end{equation}
For clarity, when $b=0$, we use $a=3\lambda^2(2\lambda^2+1)$.
The first two equations in \eqref{eq:3.7} involving the third direction follow
from the trace relation and the contractions
$3h_{113}(h_{113l}-h_{223l})=0$ for $l=1,2$; the components with two indices $3$
follow from Lemma \ref{lem:3.2}. Consequently $x=0$, and Lemma \ref{lem:3.4} gives
\[
 4a\lambda h_{1111}=a\{-34a/9+\lambda^2(72\lambda^2+18)\}
 =\frac43a\lambda^2(37\lambda^2+5).
\]
Lemma \ref{lem:3.4} yields
\begin{equation}\label{bzero:eq:x}
 h_{1111}=\frac{\lambda(37\lambda^2+5)}3.
\end{equation}
Further, we get from Lemma \ref{lem:3.3} 
\begin{equation}\label{bzero:eq:y}
 h_{1112}^2=\frac{\lambda^2}{9}(47-325\lambda^2-1567\lambda^4).
\end{equation}
More explicitly, Lemma \ref{lem:3.3} gives
$\lambda^2(h_{1111}^2+h_{1112}^2)+a\lambda h_{1111}=13a^2/9$.
Thus
\[
\begin{aligned}
 h_{1112}^2
 &=13\lambda^2(2\lambda^2+1)^2-\lambda^2(37\lambda^2+5)^2/9-\lambda^2(2\lambda^2+1)(37\lambda^2+5)\\
 &=\frac{\lambda^2}{9}\{117(2\lambda^2+1)^2-(37\lambda^2+5)^2-9(2\lambda^2+1)(37\lambda^2+5)\},
\end{aligned}
\]
which gives \eqref{bzero:eq:y}.
In view of \eqref{eq:PQ},  the three successive exchanges giving $h_{ii333}-h_{333ii}$ are
\begin{equation}\label{eq:3.8}
 h_{ii333}-h_{333ii}=\bar P_{3ii33}+\bar Q_{3i3i3}+\bar P_{33i3i}.
\end{equation}
From $H=0$ and $S=$constant, we have 
$$
\sum_ih_{iiklm}=0, \quad \sum_i\lambda_i h_{iiklm} +\sum_{ij}(h_{ijm}h_{ijkl}+h_{ijkm}h_{ijl}+h_{ijk}h_{ijlm})=0.
$$
From $\lambda_1=\lambda_2=\lambda$ and $\lambda_3=-2\lambda$, we obtain
\begin{equation}\label{bzero:eq:S3}
 3\lambda h_{33klm}
 =\sum_{ij}(h_{ijm}h_{ijkl}+h_{ijkm}h_{ijl}+h_{ijk}h_{ijlm}).
\end{equation}
Differentiating  $\sum_{i,j,k}h_{ijk}^2=S(S+3)$ gives, from $b=0$, 
\begin{equation}\label{eq:N2}
 3h_{113}(h_{113lm}-h_{223lm})=-\sum_{ijk}h_{ijkl}h_{ijkm}.
\end{equation}
In particular, \eqref{bzero:eq:S3} and \eqref{eq:N2} gives
\begin{equation}\label{eq:3.13}
\begin{aligned}
& h_{33311}=\frac{h_{113}(2h_{1111}+5h_{3311})}{3\lambda}=h_{113}\dfrac{134\lambda^2+40}{9},\\
& h_{33322}=-\frac{h_{113}(2h_{1111}+5h_{3322})}{3\lambda}=-h_{113}\dfrac{134\lambda^2+40}{9}\\
&h_{11311}+h_{22311}=-h_{33311}=-h_{113}\dfrac{134\lambda^2+40}{9}.
\end{aligned}
\end{equation}

\begin{equation}\label{eq:3.14}
\begin{aligned}
 &3h_{113}(h_{11311}-h_{22311})=-\sum_{ijk}h_{ijk1}^2=-4(h_{1111}^2+h_{1112}^2)
 -6\dfrac{2a}{3\lambda}(h_{1111}+\dfrac{2a}{3\lambda}),\\
 &h_{33113}=\dfrac{h_{113}}{3\lambda}(2h_{1111}-h_{3311})=h_{113}\dfrac{62\lambda^2+4}9.
 \end{aligned}
\end{equation}
Here we used
\begin{equation*}
\begin{split}
&\sum_{i,j,k}h_{ijk1}^{2}
=\sum_{i\neq j\neq k}h_{ijk1}^{2}+3\sum_{i\neq k}h_{iik1}^{2}+\sum_{i}h_{iii1}^{2}
=4(h_{1111}^{2}+h_{1112}^{2})+6(h_{1111}h_{3311}+h_{3311}^{2}).
\end{split}
\end{equation*}
From \eqref{eq:3.13} and \eqref{eq:3.14}, we have by using \eqref{bzero:eq:x} and \eqref{bzero:eq:y}
\begin{equation}\label{eq:3.15}
\begin{aligned}
&h_{11311}=-h_{113}\dfrac{(143\lambda^2+58)}9, \quad h_{22311}={h_{113}}(\lambda^2+2).
\end{aligned}
\end{equation}
 \eqref{bzero:eq:S3} gives 
 $$
 h_{33213}=\frac{2h_{113}}{3\lambda}h_{1112}.
 $$
 From  $\sum_{i,j,k}h_{ijk1}h_{ijk2}=0$, we have
\begin{equation}\label{eq:3.16}
 h_{11213}=h_{22213}=-\frac12h_{33213}=-\frac{h_{113}}{3\lambda}h_{1112}.
\end{equation}
By a direct computation, we obtain
\begin{equation}\label{eq:3.17}
\begin{aligned}
 &\bar P_{32233}=-\bar P_{31133}=(8\lambda^2+1)h_{113},  \\
 &\bar Q_{32323}=-\bar Q_{31313}=(4\lambda^2+2)h_{113}, \\
 &\bar P_{33232}=-\bar P_{33131}=(4\lambda^2+2)h_{113}.
\end{aligned}
\end{equation}
From \eqref{eq:3.8} and \eqref{eq:3.17}, we have 
\begin{equation}\label{bzero:eq:Vexchange}
\begin{aligned}
& h_{11333}-h_{33311}=\bar P_{31133}+\bar Q_{31313}+\bar P_{33131}=-(16\lambda^2+5)h_{113},\\
 &h_{22333}-h_{33322}=\bar P_{32233}+\bar Q_{32323}+\bar P_{33232}=(16\lambda^2+5)h_{113}.
\end{aligned}
\end{equation}
Because of \eqref{eq:PQ}, we have
\begin{equation}\label{eq:3.19}
\begin{aligned}
 h_{11113}-h_{11311}&=\bar Q_{11113}+\bar P_{11131}=5h_{113}(2\lambda^2+1),\\
 h_{12213}-h_{22311}&=\bar Q_{12213}+\bar P_{22131}=-h_{113}(2\lambda^2+1),\\
 h_{12321}-h_{12213}&=\bar P_{21321}+\bar Q_{21231}=0,\\
 h_{11213}-h_{11312}&=\bar P_{11213}+\bar Q_{11123}+\bar P_{11132}=0,\\
 h_{22213}-h_{22312}&=\bar Q_{22213}+\bar P_{22231}+\bar Q_{22321}=0.
\end{aligned}
\end{equation}
Twice differentiating \eqref{eq:2.2}, we have  
\begin{equation}\label{eq:}
\begin{aligned}
&h_{ijklmn}-h_{ijlkmn}=\sum_rh_{irmn}R_{rjkl}+\sum_rh_{rjmn}R_{rikl}+\sum_rh_{ir}R_{rjkl;mn}+\sum_rh_{rj}R_{rikl;mn}\\
&+\sum_rh_{irm}R_{rjkl;n}+\sum_rh_{rjm}R_{rikl;n}
+\sum_rh_{irn}R_{rjkl;m}+\sum_rh_{rjn}R_{rikl;m}.
\end{aligned}
\end{equation}
Hence, we infer
$$
\begin{aligned}
 h_{113113}-h_{331111}
   &=\lambda(12\lambda^4+24\lambda^2+9)-(12\lambda^2+3)h_{1111},\\
 h_{223113}-h_{332211}
   &=\lambda(52\lambda^4+40\lambda^2+7)+(12\lambda^2+3)h_{1111}.
\end{aligned}
$$
From the above two equations and \eqref{bzero:eq:x},  we obtain 
\begin{equation}\label{eq:Xi}
\begin{aligned}
& h_{113113}-h_{223113}
       -h_{331111}+h_{332211}\\
       &=\lambda(-40\lambda^4-16\lambda^2+2)-(24\lambda^2+6)h_{1111}\\
       &=-\lambda(336\lambda^4+130\lambda^2+8)=\Xi.
\end{aligned}
\end{equation}
$\nabla_l\nabla_m\nabla_n\nabla_kS=0$ and $\sum_ih_{iiklmn}=0$ give
\begin{equation}\label{eq:F}
 3\lambda(h_{331111}-h_{332211})-\mathcal F=0,
\end{equation}
where 
\begin{align*}
 \mathcal F=\sum_{ij}\big(&4h_{ij1}h_{ij111}
                -2h_{ij1}h_{ij221}-2h_{ij2}h_{ij211}+3h_{ij11}^2-h_{ij11}h_{ij22}-2h_{ij21}^2\big).
\end{align*}
Lemma 3.2, \eqref{eq:3.7} and \eqref{bzero:eq:Vexchange}  yield, from $h_{2211}=h_{1122}=-h_{1111}-2\lambda(2\lambda^2+1)$
$$
\sum_{i,j}4h_{ij1}h_{ij111}=8h_{113}h_{11311}=-8\lambda^2(2\lambda^2+1)\dfrac{(143\lambda^2+58)}3,
$$
$$
   \sum_{i,j} (-2h_{ij1}h_{ij221}-2h_{ij2}h_{ij211})=4h_{113}^2(2\lambda^2+1)=12\lambda^2(2\lambda^2+1)^2,
   $$
$$
\sum_{i,j}(3h_{ij11}^2-h_{ij11}h_{ij22}-2h_{ij21}^2)=4h_{1111}^2+4h_{1112}^2+4\lambda^2(2\lambda^2+1)^2=36\lambda^2(2\lambda^2+1)(1-\lambda^2).
$$
Thus, we obtain, from \eqref{eq:3.15},
\begin{equation}\label{eq:F1}
 \begin{aligned}
 &\mathcal F=-8\lambda^2(2\lambda^2+1)\dfrac{(143\lambda^2+58)}3+12\lambda^2(2\lambda^2+1)^2+36\lambda^2(2\lambda^2+1)(1-\lambda^2)\\
  &=-\dfrac{20}3\lambda^2(2\lambda^2+1)(59\lambda^2+16).
 \end{aligned}
\end{equation}
In view of \eqref{eq:Xi} and \eqref{eq:F}, we get 
\begin{equation}\label{eq:FXi}
 3\lambda\bigl(h_{113113}-h_{223113}\bigl)=\mathcal F+3\lambda\Xi.
\end{equation}
From $\nabla_l\nabla_m\nabla_n\sum_{i,j,k}h_{ijk}^2=0$, we have
$$
\sum_{i,j,k}h_{ijk}h_{ijklmn}+\sum_{i,j,k}h_{ijkn}h_{ijklm}+\sum_{i,j,k}h_{ijkm}h_{ijkln}+\sum_{i,j,k}h_{ijkmn}h_{ijkl}=0.
$$
Hence, 
\begin{align*}
 0 =\sum_{ijk}\big(&h_{ijk}h_{ijk113}+h_{ijk3}h_{ijk11}
                         +2h_{ijk1}h_{ijk13}\big).
\end{align*}
By \eqref{eq:3.1} and  $b=0$, we have 
$$
\sum_{ijk}h_{ijk}h_{ijk113}=3h_{113}(h_{113113}-h_{223113})
$$
From Lemma \ref{lem:3.2}, \eqref{eq:3.13}, \eqref{eq:3.14},  \eqref{eq:3.16} and \eqref{eq:3.19}, we have 
\begin{align*}
 \sum_{ijk}h_{ijk3}h_{ijk11}
 &=-3\lambda(2\lambda^2+1)h_{11311}-3\lambda(2\lambda^2+1)h_{22311}+2\lambda(2\lambda^2+1) h_{33311}\\
 &=5\lambda(2\lambda^2+1) h_{33311}=5\lambda(2\lambda^2+1)\dfrac{134\lambda^2+40}{9} h_{113},
\end{align*}

\begin{align*}
 &\sum_{ijk}h_{ijk1}h_{ijk13}\\
 ={}&h_{1111} h_{11113}+3h_{1121} h_{11213}+3h_{2211}h_{12213}
                         +h_{2221} h_{22213}+3h_{3311}h_{13313}\\
 ={}&h_{1111}\bigl(h_{11311}+5h_{113}(2\lambda^2+1)\bigl)-\frac{h_{113}}{\lambda}h_{1112}^2\\
& -3\bigl(h_{1111}+2\lambda(2\lambda^2+1)\bigl)\bigl(h_{22311}-h_{113}(2\lambda^2+1)\bigl)
                         +\frac{h_{113}}{3\lambda}h_{1112}^2+6\lambda(2\lambda^2+1) h_{13313}\\
= {}&h_{1111}\bigl(-h_{113}\dfrac{(143\lambda^2+58)}9+5h_{113}(2\lambda^2+1)\bigl)-\frac{2h_{113}}{3\lambda}h_{1112}^2\\
& -3\bigl(h_{1111}+2\lambda(2\lambda^2+1)\bigl)\bigl(h_{113}(\lambda^2+2)-h_{113}(2\lambda^2+1)\bigl)
     +6\lambda(2\lambda^2+1) h_{113}\dfrac{62\lambda^2+4}9\\
=&-\frac{\lambda(37\lambda^2+5)}3\dfrac{53\lambda^2+13}9h_{113}
-\frac{2\lambda}{27}(47-325\lambda^2-1567\lambda^4)h_{113}\\
&+\lambda(49\lambda^2+11)(\lambda^2-1)h_{113}+2\lambda(2\lambda^2+1) h_{113}\dfrac{62\lambda^2+4}3\\
=&\frac{2\lambda}{27}(-192+69\lambda^2+2364\lambda^4)h_{113}.\\
\end{align*}
Hence
\begin{equation}\label{eq:3.25}
 3h_{113}(h_{113113}-h_{223113})=-\mathcal E,
\end{equation}
where
\begin{equation}\label{eq:E}
\begin{aligned}
 \mathcal E
 &=\sum_{ijk}(h_{ijk3}h_{ijk11}+2h_{ijk1}h_{ijk13})\\
 &=5\lambda(2\lambda^2+1) \dfrac{134\lambda^2+40}{9} h_{113}+\frac{4\lambda}{27}(-192+69\lambda^2+2364\lambda^4)h_{113}\\
 &=\dfrac{2\lambda}{9}(-28+581\lambda^2+2246\lambda^4)h_{113}.\\
\end{aligned}
\end{equation}
We infer from \eqref{eq:FXi} and \eqref{eq:3.25}
\begin{equation}\label{bzero:eq:scalar}
 0=h_{113}\mathcal F+3\lambda h_{113}\Xi+\lambda\mathcal E.
\end{equation}
According to \eqref{eq:Xi}, \eqref{eq:F1} and \eqref{eq:E}, we have 
\begin{equation*}
\begin{aligned}
 0
 &=-\dfrac{20}3(2\lambda^2+1)(59\lambda^2+16)-3(336\lambda^4+130\lambda^2+8)\\
 &+\dfrac{2}{9}(-28+581\lambda^2+2246\lambda^4),
\end{aligned}
\end{equation*}
that is,
\begin{equation}\label{bzero:eq:contradiction}
 0=2915\lambda^4+1952\lambda^2+308,
\end{equation}
which is impossible.
\end{proof}

According to Proposition 3.5 and Proposition 3.6, we know $a>0, b>0$. We put 
\begin{equation}\label{double:eq:T}
 h_{111}=-h_{122}=p,\quad h_{112}=-h_{222}=q,\quad
 h_{113}=-h_{223}=c.
\end{equation}
 $a=c^2>0$ and $b=p^2+q^2>0$, and 
\begin{equation}\label{eq:3.28}
 a=3\lambda^2(2\lambda^2+1)-\frac23b.
\end{equation}
The last relation is $6a+4b=S(S+3)$ with $S=6\lambda^2$.
\\
Let $X=\lambda h_{1111}$ and $Y=\lambda h_{1112}$. 
$\nabla_l\sum_{i,j,k}h_{ijk}^2=0$ and $\sum_ih_{iijk}=0$ imply
\begin{equation}\label{eq:3.29}
\begin{aligned}
&0=\sum_{i,j,k}h_{ijk}h_{ijk1}\\
=&h_{111}h_{1111}+h_{222}h_{2221}+3h_{112}h_{1121}+3h_{113}h_{1131}+3h_{221}h_{2211}+3h_{223}h_{2231}\\
&0=\sum_{i,j,k}h_{ijk}h_{ijk2}\\
=&h_{111}h_{1112}+h_{222}h_{2222}+3h_{112}h_{1122}+3h_{113}h_{1132}+3h_{221}h_{2212}+3h_{223}h_{2232}\\
&0=\sum_{i,j,k}h_{ijk}h_{ijk3}\\
=&h_{111}h_{1113}+h_{222}h_{2223}+3h_{112}h_{1123}+3h_{113}h_{1133}+3h_{221}h_{2213}+3h_{223}h_{2233}\\
\end{aligned}
\end{equation}
To obtain the relation between $X$ and $Y$, use the trace identities
$h_{1113}+h_{2213}=-h_{3313}$ and
$h_{1123}+h_{2223}=-h_{3323}$. The first two contractions above give
\[
\begin{aligned}
0&=4pX+4qY+2p(a+b)+3c\lambda(h_{1113}-h_{1223}),\\
0&=4pY-4qX-2q(a+b)+3c\lambda(h_{1123}-h_{2223}).
\end{aligned}
\]
By Lemma \ref{lem:3.2}, $3c\lambda h_{3313}=2ap$ and
$3c\lambda h_{3323}=2aq$. Solving these pairs of sum and difference
relations yields
\[
\begin{aligned}
3c\lambda h_{1113}&=-2pX-2qY-p(2a+b),\\
3c\lambda h_{1123}&=2qX-2pY+qb,\\
3c\lambda h_{1223}&=2pX+2qY+pb,\\
3c\lambda h_{2223}&=-2qX+2pY-q(2a+b).
\end{aligned}
\]
Multiplying the third formula of \eqref{eq:3.29} by $3c\lambda$ and substituting the above four expressions into it gives
\[
\begin{aligned}
0&=8(q^2-p^2)X-16pqY+2(a+2b)(q^2-p^2),\\
\end{aligned}
\]
that is, 
\[
\begin{aligned}
0&=(q^2-p^2)\left(X+\frac{a+2b}{4}\right)-2pqY.
\end{aligned}
\]
Since $(q^2-p^2)^2+4p^2q^2=b^2>0$, there is a real number $w$ such that
\begin{equation}\label{eq:XY}
 X=-\frac{a+2b}{4}+2pq w,\qquad Y=(q^2-p^2)w.
\end{equation}
Indeed, $(X+(a+2b)/4,Y)$ is orthogonal to $(q^2-p^2,-2pq)$,
so it is a multiple of $(2pq,q^2-p^2)$. This also covers $pq=0$.
The multiple is unique, namely
\[
 w=\frac{2pq(X+(a+2b)/4)+(q^2-p^2)Y}{b^2}.
\]
According to Lemma \ref{lem:3.2} and  \eqref{eq:XY}, we conclude 
\begin{equation}\label{eq:3.31}
\begin{aligned}
 3c\lambda h_{1111}&=3c\lambda h_{2222}=3cX, \quad &3c\lambda h_{1122}=&-3cX-2c(a+b),\\
 3c\lambda h_{1112}&=3cY,  \quad &3c\lambda h_{1222}=&-3cY,\\
 3c\lambda h_{1113}&=-2pX-2qY-p(2a+b), \quad 
 &3c\lambda h_{1223}=&-2pa-3c\lambda h_{1113},\\
 3c\lambda h_{1123}&=2qX-2pY+qb,  \quad &3c\lambda h_{2223}=&-2qa-3c\lambda h_{1123}, \\
 3c\lambda h_{1333}&=2pa, \quad &3c\lambda h_{2333}=&2qa,\\
 3c\lambda h_{3333}&=2ac, \quad &3c\lambda h_{1233}=&0,\\
 3c\lambda h_{1133}&=3c\lambda h_{2233}=-ac, \quad &3c\lambda h_{3311}=&3c\lambda h_{3322}=2c(a+b).
\end{aligned}
\end{equation}
Define
$$
B_m=9c^2\lambda^2\sum_{i,j,k}h_{ijkm}h_{ijk3}
$$
and 
$$
U=-2pX-2qY-p(2a+b), \quad V=2qX-2pY+qb.
$$
Equation \eqref{eq:3.31} gives the following table; $d_{ijk}$ denotes the number of permutations of $i,j,k$.
\[
\begin{array}{c|c|ccc}
ijk&d_{ijk}&3c\lambda h_{ijk1}&3c\lambda h_{ijk2}&3c\lambda h_{ijk3}\\\hline
111&1&3cX&3cY&U\\
112&3&3cY&-3cX-2c(a+b)&V\\
113&3&U&V&-ac\\
122&3&-3cX-2c(a+b)&-3cY&-2ap-U\\
123&6&V&-2ap-U&0\\
133&3&2c(a+b)&0&2ap\\
222&1&-3cY&3cX&-2aq-V\\
223&3&-2ap-U&-2aq-V&-ac\\
233&3&0&2c(a+b)&2aq\\
333&1&2ap&2aq&2ac\\
\end{array}
\]
Thus
\[
\begin{aligned}
 B_1&=3cXU+9cYV-3acU+3(-3cX-2c(a+b))(-2ap-U)\\
 &\quad+12acp(a+b)-3cY(-2aq-V)-3ac(-2ap-U)+4a^2cp\\
 &=2c\{-12p(X^2+Y^2)-3p(3a+4b)X-3aqY
 +p(11a^2+3ab-3b^2)\},\\
 B_2&=2c\{-12q(X^2+Y^2)-3q(3a+4b)X+3apY
 +q(11a^2+3ab-3b^2)\}.
\end{aligned}
\]
In view of \eqref{eq:XY}, we obtain
\[
\begin{aligned}
 B_1&=c\{p(25a^2+15ab-24b^2w^2)-6abqw\},\\
 B_2&=c\{q(25a^2+15ab-24b^2w^2)-6abpw\}.
\end{aligned}
\]
Using \eqref{eq:3.28}, we have the following lemma.

\begin{lemma}
\begin{equation}
\begin{aligned}
B_1&= c\biggl[p\{\frac{10}{9}b^2-55\lambda^2(2\lambda^2+1)b+225\lambda^4(2\lambda^2+1)^2\bigl\}\\
&-qb\bigl\{18\lambda^2(2\lambda^2+1)-4b\bigl\} w-24pb^2w^2\biggl],\\
B_2&=c\biggl[q\bigl\{\frac{10}{9}b^2-55\lambda^2(2\lambda^2+1)b+225\lambda^4(2\lambda^2+1)^2\bigl\}\\
&-pb\bigl\{18\lambda^2(2\lambda^2+1)-4b\bigl\} w-24qb^2w^2\biggl].
\end{aligned}
\end{equation}
\end{lemma}

We define
\begin{align}
 P_{ijklm}=3c\lambda^2\bar P_{ijklm}=3c\lambda^2\sum_r\big(&h_{irm}R_{rjkl}+h_{rjm}R_{rikl}
                      +h_{ir}R_{rjkl;m}+h_{rj}R_{rikl;m}\big),\notag\\
 Q_{ijklm}=3c\lambda^2\bar  Q_{ijklm}=3c\lambda^2\sum_r\big(&h_{rjk}R_{rilm}+h_{irk}R_{rjlm}
                                      +h_{ijr}R_{rklm}\big),\notag\\
 J_{klm}=c\lambda\sum_{ij}\big(&h_{ijm}h_{ijkl}
                      +h_{ijkm}h_{ijl}+h_{ijk}h_{ijlm}\big).
 \label{double:eq:PQJ}
\end{align}
Here $R_{ijkl;m}$ is obtained by differentiating the full Gauss equation:
\[
 R_{ijkl;m}=h_{ikm}h_{jl}+h_{ik}h_{jlm}
                           -h_{ilm}h_{jk}-h_{il}h_{jkm}.
\]
For completeness, we give the components of $J$, $P$ and $Q$ used below.
At $p_0$, the Gauss equation gives
\[
 R_{ijkl}=(\lambda_i\lambda_j-1)(\delta_{ik}\delta_{jl}-\delta_{il}\delta_{jk}).
\]
In the expression for $P$, the two curvature derivative terms reduce to
$(\lambda_i-\lambda_j)R_{ijkl;m}$. For instance,
\[
\begin{aligned}
 P_{12123}&=3c\lambda^2\{c(\lambda^2-1)-c(1-\lambda^2)\}=6a\lambda^2(\lambda^2-1),\\
 P_{13311}&=3c\lambda^2\{p(2\lambda^2+1)+3\lambda(2\lambda p)\}=3cp\lambda^2(8\lambda^2+1),\\
 Q_{11331}&=3c\lambda^2\,p(2\lambda^2+1).
\end{aligned}
\]
Similarly, the nonzero components of $P$ and $Q$ are given as follows
\[
\begin{aligned}
P_{13322}=P_{23321}&=- 3 c p \lambda^2 \left(8 \lambda^2 + 1\right) ,\qquad
&P_{22122}&=- 6 c p \lambda^2 \left(\lambda^2 - 1\right) ,\\
P_{12122}=P_{22121}&=6 c q \lambda^2 \left(\lambda^2 - 1\right) ,\qquad 
&P_{11131}&=P_{33232}=6 a\lambda^2 \left(2\lambda^2 + 1\right) , \\
P_{11121}&=- 6 c q \lambda^2 \left(\lambda^2 - 1\right) ,\qquad 
&P_{33131}&=- 6 a\lambda^2 \left(2\lambda^2 + 1\right) ,\\
P_{12123}&=6 a \lambda^2 \left(\lambda^2 - 1\right) ,\qquad 
&P_{11122}=P_{12121}&=6 c p \lambda^2 \left(\lambda^2 - 1\right) ,\\
P_{21321}&=- 3 a \lambda^2 \left(2 \lambda^2 + 1\right) ,\qquad 
&P_{12231}&=3 a \lambda^2 \left(2\lambda^2 + 1\right) ,\\
P_{13313}=P_{32233}&=3 a \lambda^2 \left(8\lambda^2 + 1\right) ,\qquad 
&P_{23323}=P_{31133}&=- 3 a \lambda^2 \left(8\lambda^2 + 1\right) ,\\
P_{13311}&=3 c p \lambda^2 \left(8\lambda^2 + 1\right) ,\qquad 
&P_{13312}=P_{13321}&=3 c q\lambda^2 \left(8\lambda^2+ 1\right) ,\\
P_{23322}&=- 3 c q \lambda^2 \left(8 \lambda^2 + 1\right).
\end{aligned}
\]

\[\begin{aligned}
Q_{22332}&=- 3 c q \lambda^2 \left(2\lambda^2 + 1\right) , \qquad 
&Q_{11112}=Q_{22121}&=- 9 c q \lambda^2 \left(\lambda^2 - 1\right) ,\\
Q_{12332}&=- 3 c p \lambda^2 \left(2\lambda^2+ 1\right) ,\qquad 
&Q_{11121}=Q_{12212}&=9 c q\lambda^2 \left(\lambda^2 - 1\right) ,\\
Q_{11221}=Q_{22212}&=- 9 c p\lambda^2 \left(\lambda^2- 1\right) ,\qquad \ \ 
&Q_{11331}&=3 c p\lambda^2 \left(2\lambda^2 + 1\right) ,\\
Q_{11212}=Q_{22221}&=9 c p\lambda^2 \left(\lambda^2 - 1\right) ,\qquad \quad
&Q_{11113}&=9 a \lambda^2 \left(2 \lambda^2 + 1\right) ,\\
Q_{32323}&=6 a \lambda^2 \left(2\lambda^2+ 1\right) ,\qquad \quad 
&Q_{11332}&=3 c q \lambda^2\left(2 \lambda^2+ 1\right) ,\\
Q_{13313}=Q_{31313}&=- 6 a \lambda^2\left(2\lambda^2+ 1\right) ,\qquad 
&Q_{12213}&=- 3 a \lambda^2 \left(2 \lambda^2 + 1\right) ,\\
Q_{21231}&=3 a\lambda^2 \left(2\lambda^2 + 1\right).
\end{aligned}\]
To compute $J$, for example, by \eqref{eq:3.31},
\[
\begin{aligned}
 J_{111}&=3c\lambda\{ph_{1111}+2qh_{1112}-ph_{2211}+2ch_{1131}\}\\
 &=3cpX+6cqY+3cpX+2cp(a+b)\\
 &\quad+2c\{-2pX-2qY-p(2a+b)\}\\
 &=2c(pX+qY-ap).
\end{aligned}
\]
Also,
\[
\begin{aligned}
 J_{113}&=c\lambda\{ch_{1111}-ch_{2211}+2ph_{1113}
 +4qh_{1123}-2ph_{2213}+4ch_{1133}\}\\
 &=2aX-\frac23a^2+\frac23ab+\frac83(q^2-p^2)X
 -\frac{16}{3}pqY\\
 &\quad-\frac43ap^2+\frac43b(q^2-p^2)
 =2aX-\frac23a^2,
\end{aligned}
\]
where the last equality follows from \eqref{eq:XY}. In the same way we obtain
\[\begin{aligned}
J_{111}&=- 2 c \left(- X p - Y q + a p\right), \qquad 
&J_{112}&=\frac{2 c \left(- X q + Y p - 3 a q - 2 b q\right)}{3},\\
J_{122}&=\frac{2 c \left(X p + Y q + 3 a p + 2 b p\right)}{3},  \qquad 
&J_{222}&=2 c \left(- X q + Y p + a q\right),\\
J_{113}&=- \frac{2 a \left(- 3 X + a\right)}{3},  \qquad 
&J_{223}&=\frac{2 a \left(- 3 X + a\right)}{3},\\
J_{123}&=2 Y a,  \qquad   
&J_{133}&=- \frac{4 c \left(2 X p + 2 Y q + b p\right)}{3},\\
J_{233}&=- \frac{4 c \left(- 2 X q + 2 Y p - b q\right)}{3},  \qquad  
&J_{333}&=0.
\end{aligned}
\]
The Ricci equations and the third derivatives of $S$ give
\begin{align}
 3c\lambda^2(h_{ijklm}-h_{ijlkm})&=P_{ijklm},\notag\\
 3c\lambda^2(h_{ijklm}-h_{ijkml})&=Q_{ijklm},\notag\\
 3c\lambda^2h_{33klm}&=J_{klm}.
 \label{double:eq:exchanges}
\end{align}
In order to compute every component needed in $\sum h_{ijkl}h_{ijkl3}$ from just
\[
 r_0=3c\lambda^2h_{11113},\qquad r_1=3c\lambda^2h_{11123}, 
\]
we infer, explicitly, 
\begin{equation}\label{double:eq:roots}
 \begin{aligned}
 &r_2=3c\lambda^2h_{11223}=3c\lambda^2h_{22113}+P_{12123}=-r_0-J_{113}+P_{12123},\\
 &r_3=3c\lambda^2h_{12223}=-r_1-J_{123},\qquad r_4=3c\lambda^2h_{22223}=-r_2-J_{223}
\end{aligned}
\end{equation}
and  all components $3c\lambda^2h_{ijkm3}$ with $i\le j\le k$; symmetry
in the first three indices supplies all others.
\begin{lemma}\label{lem:3.8}
\[
\begin{aligned}
3c\lambda^2h_{11113}&=r_0,  \quad &3c\lambda^2h_{11123}&=r_1, \\
3c\lambda^2h_{11133}&=J_{111}-P_{13311}-Q_{11331}-P_{11313}, \quad &3c\lambda^2h_{11213}&=r_1-P_{11123},\\
3c\lambda^2h_{11223}&=r_2,  \quad &3c\lambda^2h_{11233}&=J_{112}-P_{13312}-Q_{11332}-P_{11323},\\
3c\lambda^2h_{11313}&=J_{111}-P_{13311}-Q_{11331},  \quad
&3c\lambda^2h_{11323}&=J_{112}-P_{13312}-Q_{11332}, \\
3c\lambda^2h_{11333}&=J_{113}-P_{13313}, \quad
&3c\lambda^2h_{12213}&=r_2-P_{12123}, \\
3c\lambda^2h_{12223}&=r_3,  \quad
&3c\lambda^2h_{12233}&=J_{122}-P_{13322}-Q_{12332}-P_{12323},\\
3c\lambda^2h_{12313}&=J_{112}-P_{13312}-Q_{11332}-P_{13123}, \quad
&3c\lambda^2h_{12323}&=J_{122}-P_{13322}-Q_{12332}, \\
3c\lambda^2h_{12333}&=J_{123}-P_{13323}, \quad
&3c\lambda^2h_{13313}&=J_{113}, \\
3c\lambda^2h_{13323}&=J_{123}, \quad
&3c\lambda^2h_{13333}&=J_{133}, \\
3c\lambda^2h_{22213}&=r_3-P_{22123}, \quad
&3c\lambda^2h_{22223}&=r_4,\\
3c\lambda^2h_{22233}&=J_{222}-P_{23322}-Q_{22332}-P_{22323},\\
3c\lambda^2h_{22313}&=J_{122}-P_{13322}-Q_{12332}-P_{23123}, \quad
&3c\lambda^2h_{22323}&=J_{222}-P_{23322}-Q_{22332},\\
3c\lambda^2h_{22333}&=J_{223}-P_{23323}, \quad
&3c\lambda^2h_{23313}&=J_{123}-P_{33123},\\
3c\lambda^2h_{23323}&=J_{223}, \quad
&3c\lambda^2h_{23333}&=J_{233},\\
3c\lambda^2h_{33313}&=J_{133}-P_{33133}, \quad
&3c\lambda^2h_{33323}&=J_{233}-P_{33233},\\
3c\lambda^2h_{33333}&=J_{333}.
\end{aligned}
\]
\end{lemma}

Setting
$$
\begin{aligned}
A_1&=3cq(J_{123}+P_{22123})-9cqP_{11123}+9c^2(J_{111}-P_{13311}-Q_{11331})\\ 
&+9cpJ_{113}-9c^2(J_{122}-P_{13322}-Q_{12332}-P_{23123})
\end{aligned}
$$
$$
\begin{aligned}
A_2&=3cqJ_{223}-12cq(J_{113}-P_{12123})+9cpJ_{123}\\
&\quad+9c^2(J_{112}-P_{13312}-Q_{11332})-9c^2(J_{222}-P_{23322}-Q_{22332})
\end{aligned}
$$
Using the preceding values, we obtain
\[
\begin{aligned}
 A_1&=3cqJ_{123}+9cpJ_{113}+9a(J_{111}-J_{122})
       -54acp\lambda^2(10\lambda^2+2)\\
 &=ca\{p(-\tfrac{99}{2}a-27b-540t^2-108t)
       +6q(7p^2+3q^2)w\},\\
 A_2&=3cqJ_{223}-12cq(J_{113}-P_{12123})+9cpJ_{123}\\
 &\quad+9a(J_{112}-J_{222})-54acq\lambda^2(10\lambda^2+2)\\
 &=ca\{q(-\tfrac{43}{2}a-3b-468t^2-180t)
       -6p(p^2+5q^2)w\}.
\end{aligned}
\]
Eliminating $a$ by \eqref{eq:3.28} gives the following formulas.
\begin{lemma}
$$
\begin{aligned}
 A_1&=c\biggl[p\bigl\{-4b^2+(189\lambda^2+594\lambda^4)b
          -\frac{1539}{2}\lambda^4-4050\lambda^6-5022\lambda^8\bigl\}\\
          &+q(7p^2+3q^2)\bigl\{18\lambda^2(2\lambda^2+1)-4b\bigl\}  w\biggl],\\
 A_2&=c\biggl[q\bigl\{-\frac{68}{9}b^2+(197t+466t^2)b
          -\frac{1467}{2}\lambda^4-3258\lambda^6-3582\lambda^8\bigl\}\\
          &-p(p^2+5q^2)\bigl\{18\lambda^2(2\lambda^2+1)-4b\bigl\}  w\biggl].\\
\end{aligned}
$$
\end{lemma}
Put
\begin{equation} \label{eq:Phi}
\begin{aligned}
 \Phi={}&\lambda^8+\frac{17}{21}\lambda^6+\frac{13}{84}\lambda^4
   -\left(\frac{22}{243}\lambda^4+\frac{41}{1701}\lambda^2\right)b
   +\left(\frac4{567}w^2-\frac5{2187}\right)b^2,\\
 K={}&144\lambda^4+18\lambda^2-4a,\qquad
 \Psi=\frac{567}{2b}\Phi-\frac{14}{9}a.
\end{aligned}
\end{equation}

\begin{proposition} \label{prop:3.9} At  $p_0$, 
\begin{equation}
\begin{aligned}
 &r_0=\frac{aK}{12}+(p^2-q^2)\Psi-4apqw,\\
 &  r_1=2pq\Psi+a(p^2-q^2) w.
\end{aligned}
\end{equation}
\end{proposition}

\begin{proof}
Since  $\sum_{i,j,k}h_{ijk}^2=S(S+3)$ is constant, we have
\begin{equation}\label{double:eq:HessN}
 9c^2\lambda^2\left(\sum_{i,j,k}h_{ijk}h_{ijkm3}
                +\sum_{i,j,k}h_{ijkm}h_{ijk3}\right)=0,\qquad m=1,2.
\end{equation}
Hence, we have
\begin{equation*}
\begin{aligned}
&9c^2\lambda^2\bigl\{ h_{111}h_{11113}+h_{222}h_{22213}+3h_{112}h_{11213}+3h_{113}h_{11313}\\
&+3h_{221}h_{22113}+3h_{223}h_{22313}+\sum_{ijk}h_{ijk1}h_{ijk3}\bigl\}=0,\\
&9c^2\lambda^2\bigl\{ h_{111}h_{11123}+h_{222}h_{22223}+3h_{112}h_{11223}+3h_{113}h_{11323}\\
&+3h_{221}h_{22123}+3h_{223}h_{22323}+\sum_{ijk}h_{ijk2}h_{ijk3}\bigl\}=0,\\                     
                    \end{aligned}
\end{equation*}
\begin{equation}
\begin{aligned}
& 12cpr_0+12cqr_1+R_1=0, \quad -12cqr_0+12cpr_1+R_2=0,                   
 \end{aligned}
\end{equation}
where 
\begin{equation}
\begin{aligned}
R_1&=A_1+B_1, \qquad R_2=A_2+B_2.
                    \end{aligned}
\end{equation}
Here we used the definition of $B_m$:
$$
B_m=9c^2\lambda^2\sum_{i,j,k}h_{ijkm}h_{ijk3}.
$$ 
\begin{equation}
r_0=\dfrac{-pR_1+qR_2}{12cb}, \quad r_1=\dfrac{-qR_1-pR_2}{12cb}.
\end{equation}

From $a=3\lambda^2(2\lambda^2+1)-2b/3$, we have
\[
\begin{aligned}
 K={}&120\lambda^4+6\lambda^2+\frac83b,\quad 18\lambda^2(2\lambda^2+1)-4b=6a,\\
 3402\Phi-56ab/3={}&3402\lambda^8+2754\lambda^6+\frac{1053}{2}\lambda^4
       -(420\lambda^4+138\lambda^2)b
       +\left(\frac{14}{3}+24w^2\right)b^2.
\end{aligned}
\]
\begin{equation}
\begin{aligned}&R_1=A_1+B_1\\
&=c\biggl[p\bigl\{-4b^2+(189\lambda^2+594\lambda^4)b
          -\frac{1539}{2}\lambda^4-4050\lambda^6-5022\lambda^8\bigl\}\\
          &+q(7p^2+3q^2)\bigl\{18\lambda^2(2\lambda^2+1)-4b\bigl\}  w\biggl]\\
          &+c\biggl[p\{\frac{10}{9}b^2-55\lambda^2(2\lambda^2+1)b+225\lambda^4(2\lambda^2+1)^2\bigl\}\\
&-qb\bigl\{18\lambda^2(2\lambda^2+1)-4b\bigl\} w-24pb^2w^2\biggl]\\
&=-c\bigl\{p(aK+3402\Phi-56ab/3)-12aq(q^2+3p^2)w\bigl\}
\end{aligned}
\end{equation}
\begin{equation}
\begin{aligned}&R_2=A_2+B_2\\
&=c\biggl[q\bigl\{-\frac{68}{9}b^2+(197t+466t^2)b
          -\frac{1467}{2}\lambda^4-3258\lambda^6-3582\lambda^8\bigl\}\\
          &-p(p^2+5q^2)\bigl\{18\lambda^2(2\lambda^2+1)-4b\bigl\}  w\biggl]\\
          &+c\biggl[q\bigl\{\frac{10}{9}b^2-55\lambda^2(2\lambda^2+1)b+225\lambda^4(2\lambda^2+1)^2\bigl\}\\
&-pb\bigl\{18\lambda^2(2\lambda^2+1)-4b\bigl\} w-24qb^2w^2\biggl]\\
&=c\bigl\{q(aK-3402\Phi+56ab/3)-12ap(p^2+3q^2)w\bigl\}.
\end{aligned}
\end{equation}
Hence, we have
\[
\begin{aligned}
 &aK+3402\Phi-56ab/3\\
 ={}&4122\lambda^8+3150\lambda^6+\frac{1089}{2}\lambda^4
       -(484\lambda^4+134\lambda^2)b
       +\left(\frac{26}{9}+24w^2\right)b^2,\\
 &aK-3402\Phi+56ab/3\\
 ={}&-2682\lambda^8-2358\lambda^6-\frac{1017}{2}\lambda^4
       +(356\lambda^4+142\lambda^2)b
       -\left(\frac{58}{9}+24w^2\right)b^2.
\end{aligned}
\]
Therefore, we infer 
\begin{align}
 -(pR_1-qR_2)&=c\{abK+(p^2-q^2)(3402\Phi-56ab/3)-48abpqw\},\notag\\
 -(qR_1+pR_2)&=c\{2pq(3402\Phi-56ab/3)+12ab(p^2-q^2) w\}.
 \label{double:eq:Rcheck}
\end{align}
From \eqref{double:eq:Rcheck}, we obtain
\begin{equation}
\begin{aligned}
 &r_0=\dfrac{-pR_1+qR_2}{12cb}=\frac{aK}{12}+(p^2-q^2)\Psi-4apqw,\\
 &  r_1=\dfrac{-qR_1-pR_2}{12cb}=2pq\Psi+a(p^2-q^2) w.
\end{aligned}
\end{equation}
Here we used
\[
\frac{3402\Phi-56ab/3}{12b}
=\frac{567\Phi}{2b}-\frac{14a}{9}=\Psi.
\]
\end{proof}

\vskip2mm
On the other hand, from 
\[
 A=\sum_{i,p,j,k,l}h_{ip}h_{pj}h_{ikl}h_{jkl},
 \qquad
 B=\sum_{i,p,j,q,k}h_{ip}h_{jq}h_{ijk}h_{pqk},
\]
we infer
\begin{align}
 \mathcal D_m
=3c\lambda\nabla_m(A-2B)
={}&3c\lambda\sum_{i,j,p,k}
 (\lambda_i+\lambda_j-4\lambda_p)
                   h_{ijm}h_{jpk}h_{pik}\notag\\
 &+6c\lambda\sum_{i,j,k}
 (\lambda_i^2-2\lambda_i\lambda_j)h_{ijkm}h_{ijk}.
 \label{double:eq:D}
\end{align}
Since $S$ and $|\nabla h|^2$ are constant, 
differentiating $\sum_{i,j,k,l}h_{ijkl}^2=S(S+3)(S+9)+3(A-2B)$,  from  \eqref{eq:basic},
 gives
\begin{equation}\label{double:eq:Bochner}
 \mathcal L_3:=18c^2\lambda^3\sum_{i,j,k,m}h_{ijkm}h_{ijkm3}
                              -9c\lambda^2\mathcal D_3=0.
\end{equation}
For $m=3$, the two terms in \eqref{double:eq:D} give
\[
 \mathcal D_3=4\lambda^2\{4(p^2-q^2)X+8pqY+(a+2b)(p^2-q^2)\}=0
\]
by \eqref{eq:XY}. 
Since $3a+2b=18\lambda^4+9\lambda^2$, according to \eqref{eq:XY} and \eqref{eq:3.31}, this gives
\begin{equation}\label{eq:coefficients}
\begin{aligned}
& \mathcal L_3=12c(a+8pqw)r_0-48c(p^2-q^2) w r_1\\
&+ca\left\{\frac{56}{3}a(p^2-q^2)
             -(a+8pqw)K+48apqw+48\{(p^2-q^2)^2+8p^2q^2\}w^2\right\}=0.
\end{aligned}             
\end{equation}
\begin{proposition}\label{prop:3.10}
At $p_0$, $p^2=q^2$.
\end{proposition}
\begin{proof}
According to Proposition  \ref{prop:3.9}, we have
\begin{equation*}
\begin{aligned}
 &r_0=\frac{aK}{12}+(p^2-q^2)\Psi-4apqw,\quad   r_1=2pq\Psi+a(p^2-q^2) w.
\end{aligned}
\end{equation*}
Substituting $r_0$ and $r_1$  into \eqref{eq:coefficients}, we infer
$K,zw$, and $w^2$ cancel, leaving
\[
\begin{aligned}
\mathcal L_3/c
={}&12(a+8pqw)\bigl[aK/12+(p^2-q^2)\Psi-4apqw\bigl]
 -48(p^2-q^2) w\bigl[2pq\Psi+a(p^2-q^2) w\bigl]\\
&+a\{56a(p^2-q^2)/3-(a+8pqw)K+48apqw
  +48((p^2-q^2)^2+8p^2q^2)w^2\}\\
={}&12a(p^2-q^2)\Psi+56a^2(p^2-q^2)/3=0,
\end{aligned}
\]
that is,
\[
 0=\mathcal L_3=12ca(p^2-q^2)\Psi+\frac{56}{3}ca^2(p^2-q^2)
                      =\frac{3402ca}{b}(p^2-q^2)\Phi.
\]
Since $\frac92\lambda^2(2\lambda^2+1)-b=3a/2>0$,
the polynomial in \eqref{eq:Phi} has the elementary decomposition
\begin{align*}
 \Phi={}&\bigl\{\frac92\lambda^2(2\lambda^2+1)-b\bigl\}
 \left[\frac5{2187}\bigl\{\frac92\lambda^2(2\lambda^2+1)+b\bigl\}
                  +\frac{22}{243}\lambda^4+\frac{41}{1701}\lambda^2\right]
                           +\frac4{567}b^2w^2>0.
\end{align*}
As $c\ne0$ and $a,b>0$, it follows that $p^2-q^2=0$.
\end{proof}

\begin{lemma}\label{lem:3.11}
At $p_0$, we have 
\begin{equation}\label{positive:eq:domain}
 0<\lambda^2<\frac7{58}<\frac18,\qquad
 0<b<\frac{9(7-58\lambda^2)}{76}\,\lambda^2<\lambda^2.
\end{equation}
\end{lemma}
\begin{proof}
According to Lemma \ref{lem:3.3} and Lemma \ref{lem:3.4}, we have
\begin{equation}\label{positive:eq:CP}
 0\le\frac{21-29S}{36}Sa
       -\frac{38}{9}ab-\frac{35}{18}b^2-\frac{13}{12}S^2b,
\end{equation}
which was proved by Cheng and Peng \cite{CP}.
Substituting $S=6\lambda^2$ into \eqref{positive:eq:CP}, we obtain
\[
 0\le a\left(\frac{21-174\lambda^2}{6}\lambda^2-\frac{38}{9}b\right)
            -\frac{35}{18}b^2-39\lambda^4b.
\]
Since $a,b>0$, the expression in parentheses is strictly positive. Hence, we obtain
\[
 b<\frac{9(7-58\lambda^2)}{76}\lambda^2, \quad \lambda^2<\frac{7}{58}.
\]
This proves the assertion.
\end{proof}

Since $a,b>0$ and $p^2=q^2$, neither $p$ nor $q$ vanishes.
By changing the signs of $e_1,e_2,e_3$ independently, we may take
$p=q>0$ and $c>0$. We use $w$ in this choice of frame from now on.
Then $2pq=b$, and we know 
\begin{equation}\label{positive:eq:w}
 X=\lambda h_{1111}=-\frac{a+2b}{4}+2pq w,\qquad
Y= \lambda h_{1112}=(q^2-p^2)w=0.
\end{equation}
Substituting $h_{1123}$, $h_{2213}$, $h_{1113}$, $h_{2223}$ in \eqref{eq:3.31} and $h_{1112}=0$
into Lemma \ref{lem:3.3} and Lemma \ref{lem:3.4}, we have

\begin{lemma}\label{positive:lem:quadratics}
At $p_0$
\begin{equation}\label{positive:eq:Q}
 U_2w^2+U_0=0,\qquad V_2w^2+V_1w+V_0=0,
\end{equation}
where
\begin{equation}\label{positive:eq:A}
\begin{aligned}
 U_2={}&-\frac2{69}\lambda^2(2\lambda^2+1)b^2,\\
U_0={}&\lambda^{12}+\frac{105}{46}\lambda^{10}+\frac{141}{92}\lambda^8+\frac{59}{184}\lambda^6
 -b\left(\frac{166}{207}\lambda^8+\frac{139}{207}\lambda^6+\frac{28}{207}\lambda^4\right)
 \\
 &+b^2\left(\frac{158}{1863}\lambda^4+\frac{34}{1863}\lambda^2\right)-\frac5{5589}b^3,
 \\
 V_2={}&-\frac2{2241}b^3,\qquad V_1=-\frac{a^2b}{498},\\
 V_0={}&\lambda^{12}+\frac{195}{166}\lambda^{10}+\frac{141}{332}\lambda^8+\frac{29}{664}\lambda^6
 -b\left(\frac{31}{498}\lambda^8+\frac{13}{498}\lambda^6-\frac5{1992}\lambda^4\right)
 \\
 &-b^2\left(\frac{13}{2241}\lambda^4+\frac{13}{4482}\lambda^2\right)
       +\frac5{121014}b^3.
\end{aligned}
\end{equation}
\end{lemma}
\begin{proof}
Since $X=\lambda h_{1111}$ and $Y=\lambda h_{1112}$, from \eqref{eq:XY}, we have 
\[
 X=-\frac{a+2b}{4}+bw,\qquad Y=0.
\]
In view of \eqref{eq:3.31}, we have 
\[
\begin{aligned}
 &\lambda h_{1113}=-\frac{p(2X+2a+b)}{3c},\quad  \lambda h_{2223}=-\frac{q(2X+2a+b)}{3c}
 \\
&
 \lambda h_{1123}=\frac{q(2X+b)}{3c}, \quad   \lambda h_{2213}=\frac{p(2X+b)}{3c}.
 \end{aligned}
\]
Because of 
\[
 x=\lambda^2[3(h_{1123}^2+h_{2213}^2)+h_{1113}^2+h_{2223}^2],
 \qquad y=X^2+Y^2+(a+b)X.
\]
 using $2p^2=b$ and $c^2=a$, we get
\begin{align*}
x&=\frac{ab}{3}+\frac{16b^3}{9a}w^2,\\
y&=b^2w^2+\frac{ab}{2}w-\frac{3a^2+8ab+4b^2}{16}.
\end{align*}
Lemma \ref{lem:3.3} and Lemma \ref{lem:3.4} gives
\begin{align*}
x+2y&=\frac{26}{9}a^{2}+\frac{7}{18}ab-b^{2}+\frac{5}{4}Sb,\\
 x+4aX&=-\frac{34}{9}a^{2}-\frac{4}{3}ab+\frac{4}{3}b^{2}
+\lambda^{2}(72\lambda^{2}+18)a+\lambda^{2}(40\lambda^{2}+8)b.
\end{align*}
After multiplication by $a$ and moving the right sides to the left,
these become $F_0=F_1=0$, where
\begin{align*}
 F_0={}&\left(\frac{16}{9}b^3+2ab^2\right)w^2+a^2bw
       -\frac{235}{72}a^3-\frac{19}{18}a^2b
       +\frac12ab^2-\frac{15}{2}\lambda^{2}ab,\\
 F_1={}&\frac{16}{9}b^3w^2+4a^2bw+\frac{25}{9}a^3
       -\frac13a^2b-\frac43ab^2
       -\lambda^{2}(72\lambda^{2}+18)a^2-\lambda^{2}(40\lambda^{2}+8)ab.
\end{align*}
Finally substitute $a=3\lambda^{2}(2\lambda^{2}+1)-2b/3$, which follows from
\eqref{eq:3.28}. Ordinary multiplication gives
\[
 0=\frac{F_1-4F_0}{828}=U_2w^2+U_0,\qquad
 0=-\frac{F_1}{1992}=V_2w^2+V_1w+V_0.
\]
In particular, the coefficient of $w$ in $-F_1/1992$ is
\[
 V_1=-\frac{a^2b}{498}
 =-\frac{3}{166}\lambda^4(2\lambda^{2}+1)^2b
  +\frac{2}{249}\lambda^{2}(2\lambda^{2}+1)b^2-\frac{2}{2241}b^3.
\]
This proves \eqref{positive:eq:Q}.
\end{proof}

\begin{lemma}\label{positive:lem:wpositive}
At $p_0$, $w>0$.
\end{lemma}
\begin{proof}
From Lemma \ref{lem:3.11}, we have $0<\lambda^2<1/8$ and $0<b<\lambda^2$.
Equations \eqref{positive:eq:Q} give
\[
 U_2V_1 w+(U_2V_0-V_2U_0)=0.
\]
Since $U_2<0$ and $V_1<0$, the coefficient $U_2V_1$ is positive and 
\[
 U_2V_1=\frac{4}{154629}\lambda^2(2\lambda^2+1)b^3\bigl\{9\lambda^2(2\lambda^2+1)/2-b\bigl\}^2.
\]
The constant term of the eliminated equation is
\[
 U_2V_0-V_2U_0
 =-\frac{2b^2}{69}\lambda^2(2\lambda^2+1)V_0+\frac{2b^3}{2241}U_0.
\]
Substitution of the displayed expressions for $U_0,V_0$ and collection
of powers of $b$ give
\[
 -(U_2V_0-V_2U_0)=\frac{b^2\bigl\{9\lambda^2(2\lambda^2+1)/2-b\bigl\}}{25049898}\,N,
\]
where
\[
\begin{aligned}
 N={}&161352\lambda^{12}+189540\lambda^{10}+68526\lambda^8+7047\lambda^6\\
 &+(5400\lambda^8+3456\lambda^6+378\lambda^4)b\\
 &+(1656\lambda^24+288\lambda^2)b^2-20b^3.
\end{aligned}
\]
Thus
\begin{equation}\label{positive:eq:ND}
 w=\frac{N}{648\lambda^2(2\lambda^2+1)b\bigl\{9\lambda^2(2\lambda^2+1)/2-b\bigl\}}.
\end{equation}
Since $0<b<\lambda^2$, the only negative term satisfies
$7047\lambda^6-20b^3>7027\lambda^6>0$. Hence $N>0$, and the denominator is positive.
It follows that $w>0$.
\end{proof}

Letting $t=\lambda^2$ and $b=tz$
We consider a polynomial $G(t, b, w)$ of $w$ defined by
\begin{equation}\label{eq:gamma}
 G(t,tz,w)=t^4(\gamma_0+\gamma_1w+\gamma_2w^2+\gamma_3w^3),
\end{equation}
where
\begin{align}
 \gamma_0={}&t^4+\frac{203}{106}t^3+\frac{291}{212}t^2
 +\frac{185}{424}t+\frac{11}{212}\notag\\
 &-z\left(\frac{175}{954}t^3+\frac{49}{159}t^2
                  +\frac{217}{1272}t+\frac{119}{3816}\right)\notag\\
 &+z^2\left(\frac{11}{4293}t^2+\frac{56}{4293}t
                                    +\frac{101}{17172}\right)
 +\frac{19}{25758}tz^3-\frac7{25758}z^3-\frac5{347733}z^4,
 \label{positive:eq:g0}\\
 \gamma_1={}&z\left(\frac23t^3+\frac{50}{53}t^2
                          +\frac{47}{106}t+\frac{11}{159}\right)\notag\\
 &-z^2\left(\frac{359}{8586}t^2+\frac{202}{4293}t
                                      +\frac{449}{34344}\right)
 -z^3\left(\frac{148}{38637}t+\frac{49}{77274}\right)
 +\frac{19}{695466}z^4,\label{positive:eq:g1}\\
 \gamma_2={}&-\frac{z^3(2t+1)}{1431}+\frac{2z^4}{12879},\qquad
 \gamma_3=\frac{2z^4}{12879}.\label{positive:eq:g23}
\end{align}
\begin{proposition}\label{positive:prop:positive} At $p_0$, 
$G(t,b,w)>0$.
\end{proposition}
\begin{proof}
Since $tz=b$ and $b<\lambda^2=t$, we have $0<z<1$.
\begin{equation}
\begin{aligned}
\gamma_0>{}&t^4+\frac{203}{106}t^3+\frac{291}{212}t^2
 +\frac{185}{424}t+\frac{11}{212}\\
 &-\left(\frac{175}{954}t^3+\frac{49}{159}t^2
                  +\frac{217}{1272}t+\frac{119}{3816}\right)
                  -\frac7{25758}-\frac5{347733},\\
                  &=t^4+\frac{826}{477}t^3
              +\frac{677}{636}t^2+\frac{169}{636}t
              +\frac{56795}{2781864}>\frac1{50}.
 \end{aligned}
\end{equation}
Furthermore,
since $z^2,z^3<z$, \eqref{positive:eq:g1} yields
\[
\begin{aligned}
 \gamma_1>{}&z\left(\frac23t^3+\frac{50}{53}t^2
                          +\frac{47}{106}t+\frac{11}{159}\right)\notag\\
 &-z\left(\frac{359}{8586}t^2+\frac{202}{4293}t
                                      +\frac{449}{34344}\right)
 -z\left(\frac{148}{38637}t+\frac{49}{77274}\right)\\
&=z\left(\frac23t^3+\frac{7741}{8586}t^2
                   +\frac{30331}{77274}t
                   +\frac{17147}{309096}\right)>\frac{z}{20}.
                   \end{aligned}
\]
Also  $t=\lambda^2<1/8$ yields $2t+1<5/4$ and $2z/9<2/9$, so $\gamma_2<0$ and
\[
 |\gamma_2|<\frac{5z^3}{4\cdot1431},\qquad
 \frac{\gamma_2^2}{4\gamma_3}
 <\frac{25}{20352}z^2<\frac{z}{100}.
\]
For every real $w$, we obtain
\begin{align*}
 \gamma_1+\gamma_2w+\gamma_3w^2
 &=\gamma_3\left(w+\frac{\gamma_2}{2\gamma_3}\right)^2
                      +\gamma_1-\frac{\gamma_2^2}{4\gamma_3}
 >\frac{z}{25}.
\end{align*}
For $w\ge0$, equation \eqref{eq:gamma} therefore gives
\[
 G(t,b,w)\ge\frac{t^4}{50}>0.
\]
This proves the assertion.
\end{proof}

\begin{proof}[Proof of Theorem 3.1]
According to Proposition \ref{prop:3.10}, we have  $p=q>0$ at $p_0$.  $b=2p^2$,
$a=c^2>0$ and
\[
 a=3\lambda^2(2\lambda^2+1)-\frac23b,\qquad
 X=-\frac{a+2b}{4}+bw,\qquad Y=0.
\]
In view of Proposition \ref{prop:3.9} and $p=q$
\begin{equation}\label{last:eq:r}
 r_0=\frac{aK}{12}-2abw,\qquad
 r_1=\frac{567}{2}\Phi-\frac{14}{9}ab,
\end{equation}
where $K=144\lambda^4+18\lambda^2-4a$ and $\Phi$ are  given in \eqref{eq:Phi}.  $r_2,r_3,r_4$ are given  by 
\begin{equation}
r_2=-r_0-J_{113}+P_{12123},\qquad
 r_3=-r_1-J_{123},\qquad r_4=r_0+J_{113}-P_{12123}-J_{223}.
\end{equation}
Setting 
\begin{align*}
 s_0&=3c\lambda^2h_{11111},&s_1&=3c\lambda^2h_{11112},&s_2&=3c\lambda^2h_{11122},\\
 s_3&=3c\lambda^2h_{11222},&s_4&=3c\lambda^2h_{12222},&s_5&=3c\lambda^2h_{22222},
\end{align*}
by the Ricci identities 
\[
 3c\lambda^2(h_{ijklm}-h_{ijlkm})=P_{ijklm},\qquad
 3c\lambda^2(h_{ijklm}-h_{ijkml})=Q_{ijklm},
\]
$\sum_ih_{iiklm}=0$ and $3c\lambda^2h_{33klm}=J_{klm}$, we have 
\begin{equation}\label{eq:3.63}
\begin{aligned}
 s_2&=3c\lambda^2h_{11122}=3c\lambda^2h_{11212}+P_{11122}=3c\lambda^2h_{11221}+P_{11122}+Q_{11212}\\
&= 3c\lambda^2h_{12211}+P_{11122}+Q_{11212}+P_{12121}=-s_0-J_{111}+P_{11122}+Q_{11212}+P_{12121}.\\
\end{aligned}
\end{equation}
In the same way, we obtain
\begin{equation}\label{eq:3.64}
\begin{aligned}
 s_3&=-s_1-J_{112}+P_{12122},\quad 
 s_4=-s_2-J_{122},\qquad s_5=-s_3-J_{222}
\end{aligned}
\end{equation}
and all entries of  $3c\lambda^2h_{ijkm1}$, which we need, are listed in the following:
\begin{lemma}\label{lem:3.16}
\[
\begin{aligned}
3c\lambda^2h_{11111}&=s_0, \quad &3c\lambda^2h_{11121}=&s_1-Q_{11112},\\
3c\lambda^2h_{11131}&=r_0-Q_{11113}, \quad &3c\lambda^2h_{11211}=&s_1-Q_{11112}-P_{11121}, \\
3c\lambda^2h_{11221}&=s_2-P_{11122}-Q_{11212},\quad &3c\lambda^2h_{11231}=&r_1-P_{11123}-Q_{11213}, \\
3c\lambda^2h_{11311}&=r_0-Q_{11113}-P_{11131},\quad &3c\lambda^2h_{11321}=&r_1-P_{11123}-Q_{11213}-P_{11231},\\
3c\lambda^2h_{11331}&=J_{111}-P_{13311},\quad &3c\lambda^2h_{12211}=&s_2-P_{11122}-Q_{11212}-P_{12121},\\
3c\lambda^2h_{12221}&=s_3-P_{12122}-Q_{12212},\quad &3c\lambda^2h_{12231}=&r_2-P_{12123}-Q_{12213},\\
3c\lambda^2h_{12311}&=r_1-P_{11123}-Q_{11213}-P_{12131},\quad &3c\lambda^2h_{12321}=&r_2-P_{12123}-Q_{12213}-P_{12231},\\
3c\lambda^2h_{12331}&=J_{112}-Q_{13312}-P_{13321},\quad &3c\lambda^2h_{13311}=&J_{111},\\
3c\lambda^2h_{13321}&=J_{112}-Q_{13312},\quad &3c\lambda^2h_{13331}=&J_{113}-Q_{13313},\\
3c\lambda^2h_{22211}&=s_3-P_{12122}-Q_{12212}-P_{22121},\quad &3c\lambda^2h_{22221}=&s_4-P_{22122}-Q_{22212},\\
3c\lambda^2h_{22231}&=r_3-P_{22123}-Q_{22213},\quad &3c\lambda^2h_{22311}=&r_2-P_{12123}-Q_{12213}-P_{22131},\\
3c\lambda^2h_{22321}&=r_3-P_{22123}-Q_{22213}-P_{22231},\quad &3c\lambda^2h_{22331}=&J_{122}-P_{33122}-Q_{23312}-P_{23321},\\
3c\lambda^2h_{23311}&=J_{112}-Q_{13312}-P_{33121},\quad &3c\lambda^2h_{23321}=&J_{122}-P_{33122}-Q_{23312},\\
3c\lambda^2h_{23331}&=J_{123}-P_{33123}-Q_{23313},\quad &3c\lambda^2h_{33311}=&J_{113}-Q_{13313}-P_{33131},\\
3c\lambda^2h_{33321}&=J_{123}-P_{33123}-Q_{23313}-P_{33231},\quad &3c\lambda^2h_{33331}=&J_{133}-P_{33133}-Q_{33313}.
\end{aligned}
\]
\end{lemma}
\vskip2mm
\noindent
Furthermore, since 
\begin{equation}\label{last:eq:Hess}
 9c^2\lambda^2\left(\sum_{i,j,k}h_{ijk}h_{ijk1m}
                     +\sum_{i,j,k}h_{ijk1}h_{ijkm}\right)=0,\qquad m=1, 2, 3.
\end{equation}
Using Lemma \ref{lem:3.8} and Lemma \ref{lem:3.16}, we compute the second derivatives of $\sum_{i,j,k}h_{ijk}^2$.
In this calculation put $F_{ijkm}=3c\lambda^2h_{ijkm1}$ (with the last index $1$ suppressed).
Since $Y=0$ and $p=q$, the terms quadratic in the second covariant derivatives of $h$ are
\[
\begin{aligned}
 9c^2\lambda^2\sum_{i,j,k}h_{ijk1}^2
 &=6q^2(2X+b)^2+9c^2X^2+4p^2a^2\\
 &\quad+3\{p^2(2X+2a+b)^2+c^2(3X+2(a+b))^2
\\
 &\qquad +p^2(2X+b)^2+4c^2(a+b)^2\},\\
 9c^2\lambda^2\sum_{ijk}h_{ijk1}h_{ijk2}
 &=6pq(2X+b)^2-6pq(2X+2a+b)(2X+b)+4pqa^2.
\end{aligned}
\]
For the terms involving third covariant derivatives of $h$, we have 
\[
\begin{aligned}
 3c\sum_{ijk}h_{ijk}F_{ijk1}
 &=3c\{pF_{1111}-qF_{2221}+3qF_{1121}+3cF_{1131}
 -3pF_{1221}-3cF_{2231}\},\\
 3c\sum_{ijk}h_{ijk}(F_{ijk2}+Q_{ijk12})
 &=3c\{pF_{1112}-qF_{2222}+3qF_{1122}+3cF_{1132}
 -3pF_{1222}-3cF_{2232}\},
\end{aligned}
\]
where $\sum h_{ijk}Q_{ijk12}=0$ by the explicit values of $Q$.
Substitution of $J,P,Q$, followed by $X=-(a+2b)/4+bw$, gives
\begin{equation}\label{eq:H1}
 0=12cp(s_0+s_1)+H_1,
\end{equation}
\begin{equation}\label{eq:H2}
 0=12cp(-s_0+s_1)+H_2,
\end{equation}
where
\[
\begin{aligned}
 H_1={}&\tfrac{27}{4}a^3+\tfrac{27}{2}a^2b-324a^2t^2-162a^2t
 +9ab^2+90abt^2-90abt+18ar_0\\
 &+(36a^2b+8ab^2)w+(36ab^2+24b^3)w^2,\\
 H_2={}&\tfrac{29}{2}a^2b+3ab^2+90abt^2-90abt+18ar_1-26ab^2w
\end{aligned}
\]
 with  $t=\lambda^2$.
Equivalently,
\begin{equation}\label{last:eq:H}
 12cps_0+12cqs_1+H_1=0,\qquad -12cqs_0+12cps_1+H_2=0.
\end{equation}
Solving these equations yields
\begin{equation}\label{last:eq:s0}
 s_0=\frac{qH_2-pH_1}{12cb},\qquad s_1=-\frac{qH_1+pH_2}{12cb}.
\end{equation}
Since $S$  is  constant, 
differentiating $\sum_{i,j,k,l}h_{ijkl}^2=S(S+3)(S+9)+3(A-2B)$,  from  \eqref{eq:basic},
 gives, by using  $\mathcal D_1=3c\lambda\nabla_1(A-2B)$  in \eqref{double:eq:D}, 
\begin{equation}\label{last:eq:L1}
 0=\mathcal L_1=18c^2\lambda^3\sum_{i,j,k,m}h_{ijkm}h_{ijkm1}
                                      -9c\lambda^2\mathcal D_1.
\end{equation}
By \eqref{double:eq:D}, $\mathcal D_1=-90acpt-120bcptw$. Then,
\[
 \mathcal L_1=6c\lambda\sum_{i, j,k}\sum_{m=1}^3h_{ijkm}F_{ijkm}-9ct\mathcal D_1.
\]
The coefficient of $s_0$ is $12c(a+4bw)$ and that of $s_1$ is zero. The remaining terms give
\[
\begin{aligned}
 K_1/p={}&-65a^3-50a^2b+1302a^2t^2+300a^2t\\
 &+\{\tfrac{88}{3}a^2b+40ab^2+1512abt^2+432abt-64br_0+64br_1\}w
 -16ab^2w^2.
\end{aligned}
\]
Thus $\mathcal L_1=12c(a+4bw)s_0+K_1$. From \eqref{last:eq:s0} we infer
\begin{equation}\label{last:eq:combine}
0= 2p^2\mathcal L_1=(a+4bw)(qH_2-pH_1)+2p^2K_1,
\end{equation}
where
\[
 K_1=p\left(\mathscr K_0+\mathscr K_1w+\mathscr K_2w^2+\mathscr K_3w^3\right).
\]
with
\begin{align*}
 \mathscr K_0={}&32832t^6+36612t^5+11988t^4+945t^3\\
 &-(7536t^4+4728t^3+480t^2)b
   +\left(\frac{1376}{3}t^2+\frac{220}{3}t\right)b^2
   -\frac{80}{27}b^3,\\
 \mathscr K_1={}&(24432t^4+20760t^3+4272t^2)b\\
 &-\left(\frac{8704}{3}t^2+\frac{3128}{3}t\right)b^2
   +\frac{560}{27}b^3,\\
 \mathscr K_2={}&(672t^2+336t)b^2-\frac{224}{3}b^3,\qquad
 \mathscr K_3=128b^3.
\end{align*}
\[
 H_2-H_1=\mathscr H_0+\mathscr H_1w+\mathscr H_2w^2.
\]
The coefficients are
\begin{align*}
 \mathscr H_0={}&34344t^6+48600t^5+22842t^4+3564t^3\\
 &-(7956t^4+7308t^3+1665t^2)b+(460t^2+194t)b^2,\\
 \mathscr H_1={}&\frac{68}{3}b^3-(204t^2+102t)b^2,\qquad
 \mathscr H_2=-24b^3.\\
 \end{align*}
To see the coefficient identity explicitly, use $2p^2=b$ and expand
$(a+4bw)(H_2-H_1)+2pK_1$ in powers of $w$. The four coefficients,
in increasing order, are
\[
\begin{aligned}
 &a\mathscr H_0+b\mathscr K_0,\\
 &a\mathscr H_1+4b\mathscr H_0+b\mathscr K_1,\\
 &a\mathscr H_2+4b\mathscr H_1+b\mathscr K_2,\\
 &4b\mathscr H_2+b\mathscr K_3.
\end{aligned}
\]
For example, the last coefficient is $-96b^4+128b^4=32b^4$,
which equals $206064t^4\gamma_3$ for $b=tz$. The third coefficient is
\[
\begin{aligned}
 &-24ab^3+4b\{68b^3/3-(204t^2+102t)b^2\}\\
 &\qquad+b\{(672t^2+336t)b^2-224b^3/3\}\\
 &=-144t(2t+1)b^3+32b^4=206064t^4\gamma_2.
\end{aligned}
\]
For the first two coefficients, substitution of $a=3t(2t+1)-2b/3$
and then $b=tz$ gives $206064t^4\gamma_0$ and $206064t^4\gamma_1$,
respectively. The polynomial coefficient identity finishing this substitution is
\begin{equation}\label{last:eq:G}
0=(a+4bw)(H_2-H_1)+2pK_1=206064\,G(t,b,w),
\end{equation}
where $G$ is the polynomial in \eqref{eq:gamma}. By Proposition \ref{positive:prop:positive}, $G(t,b,w)>0$, a contradiction.
This completes the proof of Theorem 3.1.
\end{proof}

\section{A proof of Theorem \ref{thm:main}}

\begin{lemma}\label{lem:bounds}
Let $X:M^3\to H^4(-1)$  be a $3$-dimensional complete minimal hypersurface
with constant scalar curvature
in $H^4(-1)$.  For each integer $m\geq 0$, there is a
constant $C_m$, depending only on $m$ and $S$, such that
\[
    |\nabla^m h|\leq C_m \quad\text{on } M.
\]
In particular, given any sequence of points in $M$, choose at each
point an orthonormal frame that diagonalizes $h$. Then there is a
 subsequence along which all components of $h,\nabla h,\ldots,
\nabla^5 h$ converge in the chosen frames.
\end{lemma}
\begin{proof}
The key observation is that, for each $m\geq 1$, we can express
$|\nabla^m h|^2$ using only derivatives of $h$ of order less than $m$.
We prove this by induction.

First, recall that $\Delta h=-(S+3)h$. By the Ricci 
formula, we have
\[
    \Delta(\nabla^k h)=\nabla^k(\Delta h)
    +\sum_{j=0}^k \nabla^j\mathrm{Rm} * \nabla^{k-j}h
    \qquad (k\geq 1),
\]
where $\mathrm{Rm}$ is the curvature tensor of $M$ and $*$ denotes
a linear combination of contractions of tensor products.
By the Gauss equation, $\mathrm{Rm}$ is expressed in terms of the
metric and $h$. Since $S$ is constant, it follows that
$\Delta(\nabla^k h)$ involves only $h,\nabla h,\ldots,\nabla^k h$.

For $m=1$, the constancy of $|h|^2=S$ gives
\[
   |\nabla h|^2
   =\tfrac12\Delta |h|^2-\langle h,\Delta h\rangle
   =S(S+3).
\]
Now suppose that $|\nabla^m h|^2$ is a sum of contractions of
products of $h,\nabla h,\ldots,\nabla^{m-1}h$.
When we apply $\Delta$ to such a product, the two derivatives
either act on the same factor or on two different factors.
In the first case, the commutation formula above applies to that
factor. In the second case, each of the two factors gains just one
derivative. Thus $\Delta|\nabla^m h|^2$ involves derivatives of
order at most $m$. The identity
\[
    |\nabla^{m+1}h|^2
    =\tfrac12\Delta|\nabla^m h|^2
     -\langle\nabla^m h,\Delta(\nabla^m h)\rangle
\]
therefore gives the desired expression at order $m+1$.

Starting with $|h|^2=S$, these expressions give the uniform bounds
successively. Finally, in the chosen frames, the components of
$h,\nabla h,\ldots,\nabla^5 h$ together form a bounded sequence
in a fixed finite-dimensional Euclidean space. A convergent
subsequence of these vectors gives the assertion.
\end{proof}

\begin{proof}
Since $R=-6-S$ is constant, $S$ is constant. Proposition~\ref{prop:CPbound} gives $0\le S\le21/29$. Suppose $S>0$.
If $f_3$ is constant,  all principal curvatures are constant.
Lemma~\ref{lem:cartan} gives $S=0$, a contradiction. Thus $f_3$ is non-constant.
We can also assume $\sup f_3>0$ without loss 
of generality. Because  $S$  is constant,  by applying Lemma \ref{lem:omori} to
$f_3$,  there exists a sequence $\{p_m\} \subset M$ such that 
\begin{equation}
\lim_{m\to\infty} f_3(p_m)=\sup_Mf_3,\qquad
 \lim_{m\to\infty}|\nabla f_3|(p_m)=0,\qquad
 \nabla_i\nabla_if_3(p_m)\le\frac1m .
\end{equation}
Since $\lambda_i$, $f_r$ and $h_{ijk}$, $h_{ijkl}$ are bounded uniformly, Lemma \ref{lem:bounds}
implies $h_{ijklmn}$ and $h_{ijklmnp}$ are bounded. Hence,
we can assume that the principal frame $\{\vec e_i(p_m)\}$, 
$\{\lambda_i(p_m)\}$, $\{f_r(p_m)\}$ and $\{h_{ijk}(p_m)\}$, $\{h_{ijkl}(p_m)\}$,
$\{h_{ijklm}(p_m)\}$ , $\{h_{ijklmn}(p_m)\}$  
and $\{h_{ijklmnp}(p_m)\}$  are convergent
if necessary taking a subsequence. For simplicity, we still use the same symbols.
The following is proved 
in Cheng-Peng \cite{CP}: $\sup f_3=-6\lambda^3$
where  we used  $\lambda_1=\lambda_2=\lambda$ and $\lambda_3=-2\lambda$ by a permutation
of principal curvatures.
All  computations  in section 3  under the sense of limits hold. Hence, from Theorem 3.1,
this is  impossible. So $S=0$.
The image $X(M)$ is contained in a totally geodesic
$H^3(-1)$. Completeness makes the induced local isometry onto that
hyperbolic space a covering map. Since $H^3(-1)$ is simply connected,
this covering is an isometry. Thus $X(M^3)$ is isometric to the
hyperbolic space $H^3(-1)$.
\end{proof}


\begin{thebibliography}{99}
\bibitem{Cartan} \'E. Cartan,
``Familles de surfaces isoparam\'etriques dans les espaces \`a courbure constante'',
Ann. Mat. Pura Appl. (4) \textbf{17} (1938), 177--191.


\bibitem{CDK} S. S. Chern, M. do Carmo and S. Kobayashi,
``Minimal submanifolds of a sphere with second fundamental form of constant length'',
pp. 59--75 in \emph{Functional Analysis and Related Fields}, edited by
F. E. Browder, Springer, Berlin, 1970.

\bibitem{CLWY} Q.-M. Cheng, F. Li, G. Wei and J. Yin,
``An improved result on Chern conjecture'', arXiv:2610.05276v2, 2026.

\bibitem{CP} Q.-M. Cheng and Y. Peng,
``Complete minimal hypersurfaces in a hyperbolic space $H^4(-1)$'',
Pacific J. Math. \textbf{338}:2 (2025), 251--265.

\bibitem{CW} Q.-M. Cheng and Q.-R. Wan,
``Complete hypersurfaces of $\mathbb R^4$ with constant mean curvature'',
Monatsh. Math. \textbf{118} (1994), 171--204.

\bibitem{Lawson} H. B. Lawson, Jr.,
``Local rigidity theorems for minimal hypersurfaces'',
Ann. of Math. (2) \textbf{89}:1 (1969), 187--197.

\bibitem{Omori} H. Omori,
``Isometric immersions of Riemannian manifolds'',
J. Math. Soc. Japan \textbf{19}:2 (1967), 205--214.

\bibitem{PT1} C.-K. Peng and C.-L. Terng,
``Minimal hypersurfaces of spheres with constant scalar curvature'',
pp. 177--198 in \emph{Seminar on Minimal Submanifolds}, edited by
E. Bombieri, Ann. of Math. Stud. \textbf{103}, Princeton University Press,
Princeton, NJ, 1983.

\bibitem{PT2} C.-K. Peng and C.-L. Terng,
``The scalar curvature of minimal hypersurfaces in spheres'',
Math. Ann. \textbf{266}:1 (1983), 105--113.

\bibitem{Simons} J. Simons,
``Minimal varieties in Riemannian manifolds'',
Ann. of Math. (2) \textbf{88}:1 (1968), 62--105.

\bibitem{YC91}
H.~C.~Yang and Q.-M.~Cheng,
\emph{A note on the pinching constant of minimal hypersurfaces with 
constant scalar curvature in the unit sphere},
Chinese Sci. Bull. \textbf{36} (1991), 1--6.

\bibitem{YC94} H. C. Yang and Q.-M. Cheng,
``An estimate of the pinching constant of minimal hypersurfaces with
constant scalar curvature in the unit sphere'',
Manuscripta Math. \textbf{84} (1994), 89--100.

\bibitem{YC98} H. C. Yang and Q.-M. Cheng,
``Chern's conjecture on minimal hypersurfaces'',
Math. Z. \textbf{227}:3 (1998), 377--390.

\bibitem{Yau} S.-T. Yau,
``Harmonic functions on complete Riemannian manifolds'',
Comm. Pure Appl. Math. \textbf{28}:2 (1975), 201--228.


\end{thebibliography}
\end{document}